\documentclass[10pt]{article}

\usepackage{array}
\usepackage{amsthm}
\usepackage{amsmath}
\usepackage{amssymb}

\newcommand{\binomial}[2]{\genfrac{(}{)}{0pt}{}{#1}{#2}}

\newtheorem{theorem}{Theorem}[section]
\newtheorem{cor}[theorem]{Corollary}

\theoremstyle{remark}
\newtheorem*{remark}{Remark}

\allowdisplaybreaks

\title{Interpretations of higher-order differences of generalized Bell-like number sequences}
\author{
G\'{a}bor Nyul\\
Institute of Mathematics, University of Debrecen\\
H--4002 Debrecen P.O.Box 400, Hungary\\
e-mail: gnyul@science.unideb.hu
\and
Gabriella R\'{a}cz\\
Institute of Mathematics, University of Debrecen\\
H--4002 Debrecen P.O.Box 400, Hungary\\
e-mail: racz.gabriella@science.unideb.hu\\
\date{}
}

\begin{document}
\maketitle

\begin{abstract}
\noindent In this paper, we examine higher-order differences of certain generalized Bell-like number sequences. More specifically, we provide three combinatorial and graph theoretic interpretations of differences of the sequence of $r$-Bell numbers, related to counting set partitions with singletons, independent partitions of graphs, and matchings in bipartite graphs. We also study this topic for two relatives of $r$-Bell numbers, the so-called $r$-Bell--Lah numbers and $r$-Fubini numbers.
\end{abstract}

2020 Mathematics Subject Classification: 11B73, 05A18, 05C30, 05A19 

Keywords: $r$-Bell numbers, $r$-Bell--Lah numbers, $r$-Fubini numbers

\section{Definitions of $r$-Bell-like numbers}

The classical Bell numbers play a key role in enumerative combinatorics. The $n$th Bell number $B_n$ is the number of partitions of an $n$-element set ($n\geq 0$). The $r$-Bell numbers, which were introduced by L.~Carlitz \cite{Carlitz2} and I.~Mez\H{o} \cite{Mezo2011}, are among the most widely studied generalizations. If a set contains $r$ so-called distinguished elements, then by an $r$-partition we mean a partition such that these distinguished elements belong to distinct blocks, which we call distinguished blocks. Then the $n$th $r$-Bell number $B_{n,r}$ counts the $r$-partitions of an $(n+r)$-element set ($n,r\geq 0$). We clearly have $B_{n,0}=B_n$ and $B_{n,1}=B_{n+1}$, because the presence of zero or one distinguished element impose no restriction.

If we modify the definition of $r$-Bell number $B_{n,r}$ so that the blocks in the $r$-partition are ordered, which means that the order of the elements within the blocks matters, then we obtain the $n$th $r$-Bell--Lah number $L_{n,r}$ ($n,r\geq 0$). They were defined by G.~Nyul and G.~R\'{a}cz \cite{NyulRacz2020}. If we count ordered $r$-partitions, where the order of the blocks matters but the blocks themselves are unordered, then it leads to another variant, the $n$th $r$-Fubini number $F_{n,r}$ ($n,r\geq 0$). They were studied by I.~Mez\H{o} and G.~Nyul \cite{MezoNyul}. We mention that both the $r$-Bell--Lah and $r$-Fubini numbers have $r$-free variants, the ordinary Bell--Lah and Fubini numbers. An overview with further references about the combinatorial properties of these generalized Bell-like numbers can be found in \cite{GyNyR}.

\section{Difference sequences and number triangles}

In the rest of the paper, we shall study higher-order differences of the above defined combinatorial sequences. For our goal, it is worth arranging them into a triangular array in the following way.

For an arbitrary sequence $\mathcal{A}=(A_n)_{n=0}^{\infty}$ of real numbers, let $a_{n,k}=(\Delta^{n-k}\mathcal{A})_k$ ($0\leq k\leq n$), which we place in the $k$th position of the $n$th row. Clearly, the elements of the original sequence $\mathcal{A}$ can be found in the main diagonal of the array.

\begin{tabular}{ccccc}
$A_0$ &  &  &  & \\
$(\Delta\mathcal{A})_0$ & $A_1$ &  &  & \\ 
$(\Delta^2\mathcal{A})_0$ & $(\Delta\mathcal{A})_1$ & $A_2$ &  & \\ 
$(\Delta^3\mathcal{A})_0$ & $(\Delta^2\mathcal{A})_1$ & $(\Delta\mathcal{A})_2$ & $A_3$ & \\ 
$\vdots$ & $\vdots$ & $\vdots$ & $\vdots$ & $\ddots$\\
\end{tabular}
\quad
\begin{tabular}{ccccc}
$a_{0,0}$ &  &  &  & \\
$a_{1,0}$ & $a_{1,1}$ &  &  & \\ 
$a_{2,0}$ & $a_{2,1}$ & $a_{2,2}$ &  & \\ 
$a_{3,0}$ & $a_{3,1}$ & $a_{3,2}$ & $a_{3,3}$ & \\ 
$\vdots$ & $\vdots$ & $\vdots$ & $\vdots$ & $\ddots$\\
\end{tabular}

From this construction, it immediately follows that $a_{n,k}=a_{n-1,k-1}+a_{n,k-1}$ holds for $1\leq k\leq n$.

The following strategy will be useful in the proofs of our theorems: If we have another triangular array consisting of entries $a'_{n,k}$ ($0\leq k\leq n$), and we would like to show its coincidence with the above array, i.e., the equality $a'_{n,k}=a_{n,k}$ for all $0\leq k\leq n$, then it is enough to prove $a'_{n,n}=A_n$ ($n\geq 0$) and $a'_{n,k}=a'_{n-1,k-1}+a'_{n,k-1}$ ($1\leq k\leq n$).

The above type triangular array built from the sequence of ordinary Bell numbers is usually called the Bell triangle. It first appeared in a paper by C.~S.~Peirce \cite{Peirce} about mathematical logic. Several papers dealt with combinatorial meanings of the entries of the Bell triangle. Not surprisingly, a few of them are related to set partitions with restrictions: a problem proposed by H.~W.~Becker \cite{Problem2} (see also \cite{Becker} with a minor error in the parametrization), L.~Sz\H{o}ke \cite{Szoke} and J.~Quaintance, H.~Kwong \cite{Quaintance} forbade certain elements to share their blocks with some others (the latter authors spoke about non-skipping words), L.~Carlitz \cite{Carlitz1} allowed disappearing elements, while Y.~Sun and X.~Wu \cite{Sun} had a requirement about singletons. H.~W.~Becker \cite{Becker} gave an interpretation through rook placements, A.~Bernini, M. Bouvel and L. Ferrari \cite{Bernini} through pattern avoiding permutations, finally T.~Tichenor \cite{Tichenor} through graph compositions. We note that the Bell triangle also appeared in \cite{Problem1, Aitken, Cohn, Shallit}, but without any combinatorial meaning.

For the combinatorial sequences $\mathcal{B}_r=(B_{n,r})_{n=0}^{\infty}$, $\mathcal{L}_r=(L_{n,r})_{n=0}^{\infty}$ and $\mathcal{F}_r=(F_{n,r})_{n=0}^{\infty}$ introduced in the previous section, we denote by $b_{n,k,r}$, $\ell_{n,k,r}$ and $f_{n,k,r}$ ($0\leq k\leq n$, $r\geq 0$) the entries of the corresponding $r$-Bell, $r$-Bell--Lah and $r$-Fubini triangles, respectively, i.e.,
\[
b_{n,k,r}=(\Delta^{n-k}\mathcal{B}_r)_k,\,\ell_{n,k,r}=(\Delta^{n-k}\mathcal{L}_r)_k,\,f_{n,k,r}=(\Delta^{n-k}\mathcal{F}_r)_k.
\]
The purpose of the present paper is to give various interpretations of the entries of these triangles. We have to mention that our results are completely new even in case of the ordinary Bell--Lah and Fubini triangles, and partly new in case of the classical Bell triangle. For this special situation, we simply have to choose $r=0$ or $r=1$.

\section{First interpretation: partitions with singletons}

As we have mentioned above, Y.~Sun and X.~Wu \cite{Sun} gave a combinatorial interpretation of differences of the sequence of ordinary Bell numbers through partitions in which the largest element forming a singleton is fixed. This can be generalized to $r$-Bell and $r$-Bell--Lah numbers.

\begin{theorem}\label{first}
Let $0\leq k\leq n$ and $r\geq 0$. Then $b_{n,k,r}$ and $\ell_{n,k,r}$ are the numbers of those $r$-partitions of the set $\{1,\ldots, n+r+1\}$ into unordered and ordered blocks, respectively, where the last $r$ elements are the distinguished ones and $k+1$ is the largest non-distinguished element which forms a singleton.
\end{theorem}

\begin{proof}
Denote by $b'_{n,k,r}$ the number of $r$-partitions into unordered blocks described in the statement. 

For $n=k$, when $n+1$ is the largest non-distinguished element which forms a singleton, we simply remove this one-element block to arrive at an $r$-partition of the remaining elements. Therefore, $b'_{n,n,r}=B_{n,r}$.

For $1\leq k\leq n$, an $r$-partition in question can be of two types:

If $k$ also forms a singleton, then removing the block $\{k+1\}$ and decreasing the greater elements by $1$ yield an $r$-partition of the first $n+r$ positive integers such that $k$ is the largest non-distinguished element which forms a singleton. Their number is $b'_{n-1,k-1,r}$.

If $k$ does not form a singleton, then we can interchange $k$ and $k+1$ to obtain an $r$-partition of the original $n+r+1$ elements with $k$ being the largest non-distinguished element which forms a singleton. Their number is $b'_{n,k-1,r}$.

It follows that $b'_{n,k,r}=b'_{n-1,k-1,r}+b'_{n,k-1,r}$.

The proof is similar for the $r$-Bell--Lah triangle.
\end{proof}

As an immediate consequence of this theorem, we find that the $0$th columns of the $r$-Bell and $r$-Bell--Lah triangles contain the so-called associated $r$-Bell and associated $r$-Bell--Lah numbers (see \cite{GyNyR}), respectively.

\begin{cor}
Let $n,r\geq 0$. Then $b_{n,0,r}$ and $\ell_{n,0,r}$ are the numbers of $r$-partitions of an $(n+r)$-element set into unordered and ordered blocks, respectively, where every non-distinguished block has a cardinality of at least $2$.
\end{cor}

\section{Second interpretation: independent partitions}

In order to present our second interpretation, we recall the definitions of the Bell and Fubini number of a graph.

A partition of the vertex set $V(G)$ of a finite graph $G$ is called an independent partition of $G$ if every block is an independent vertex set. Then the Bell number $B_G$ and the Fubini number $F_G$ of this graph count its independent partitions and ordered independent partitions, respectively (for details and properties we need, see \cite{BaloghNyul2014, BaloghNyul2021} and references therein).

In the next theorem, we will use the following notations: $C_n$ is an $n$-edge cycle graph with $C_0$ being a one-vertex edgeless graph as a degenerate case; $K_r$ is an $r$-vertex complete graph; $G_1\cup G_2$ denotes the disjoint union of graphs $G_1$ and $G_2$.

\begin{theorem}\label{second}
Let $0\leq k\leq n$ and $r\geq 0$. Then
\[
b_{n,k,r}=
\begin{cases}
B_{C_n\cup K_r}+(-1)^{n+1}r & \text{if }k=0\\
B_{G\cup K_r} & \text{if }k\geq 1
\end{cases}
\]
and
\[
f_{n,k,r}=
\begin{cases}
F_{C_n\cup K_r}+(-1)^{n+1}2r\cdot r! & \text{if }k=0\\
F_{G\cup K_r} & \text{if }k\geq 1
\end{cases}
\]
where $G$ is an $n$-vertex forest with $k$ components.
\end{theorem}

\begin{proof}
Denote by $b'_{n,k,r}$ the right-hand side of the first equation in the theorem. Here, we have to mention that this definition is mathematically correct, because it is known that the Bell numbers of chromatically equivalent graphs are equal \cite[Theorem 2.3]{BaloghNyul2014}, hence it does not depend on the choice of the forest $G$, only on the number of its vertices and components.

Firstly, for $n=k=0$, we have
\[
b'_{0,0,r}=B_{C_0\cup K_r}-r=1=B_{0,r}.
\]
For $n=k\geq 1$, $G$ is an $n$-vertex empty graph, hence an independent partition of $G\cup K_r$ is nothing else than an $r$-partition of the $(n+r)$-element vertex set, where the distinguished elements are the vertices of the component $K_r$. Therefore, $b'_{n,n,r}=B_{n,r}$.

For $2\leq k\leq n$, let $G$ be an $n$-vertex forest with $k$ components and add a new edge $e$ that joins two vertices in distinct components. By the deletion--contraction formula \cite[Theorem 2.1]{BaloghNyul2014}, similar to the one for chromatic polynomials, we have
\[
b'_{n,k,r}=B_{G\cup K_r}=B_{(G+e)\cup K_r}+B_{((G+e)/e)\cup K_r}=b'_{n,k-1,r}+b'_{n-1,k-1,r},
\]
because $G+e$ and $(G+e)/e$ are $n$-vertex and $(n-1)$-vertex forests, respectively, both having $k-1$ components.

Finally, this identity also holds in case of $1=k\leq n$, since
\[
b'_{n,1,r}=B_{P_n\cup K_r}=B_{C_n\cup K_r}+B_{C_{n-1}\cup K_r}=b'_{n,0,r}+b'_{n-1,0,r},
\]
where $P_n$ denotes an $n$-vertex path graph.

In view of \cite[Theorems 2.1 and 2.2]{BaloghNyul2021}, the proof proceeds similarly for the $r$-Fubini triangle.
\end{proof}

\begin{remark}
We note that the solution of Problem E565 in \cite{Problem2} as well as the results of L.~Sz\H{o}ke \cite{Szoke} and J.~Quaintance, H.~Kwong \cite{Quaintance} about the entries not in the $0$th column of the ordinary Bell triangle are equivalent to our second interpretation with very special choices of the forest having a star graph or a path graph component and some isolated vertices.
\end{remark}

\section{Third interpretation: matchings in bipartite graphs}

In the third interpretation, we will count matchings in certain bipartite graphs. The motivation comes from \cite{NyulRacz2021}, where we found similar graph theoretic meanings of $r$-Bell and $r$-Bell--Lah numbers. Interestingly, we can extend these results for the entries of the $r$-Bell and $r$-Bell--Lah triangles. In order to state our theorem, we have to introduce two families of bipartite graphs with parameters $0\leq k\leq n$ and $r\geq 1$:

Consider the simple bipartite graph with partite sets $\{v_{r+1},\ldots,v_{n+r}\}$ and $\{w_1,\ldots,w_{n+r}\}$ where $v_i$ is adjacent to $w_j$ if and only if $i>j$. Denote by $G_{n,k,r}$ the graph obtained by deletion of vertex $w_{k+r}$.

On the other hand, let $H_{n,k,r}$ be the graph obtained by deletion of all edges $\{v_i,w_j\}$ satisfying $j-i=k$ from the complete bipartite graph with partite sets $A=\{v_{2r},\ldots,v_{n+2r-1}\}$ and $B=\{w_1,\ldots,w_{n+2r-1}\}$.

In the degenerate case $n=k=0$, both graphs become an edgeless graph with the empty matching as the only matching, which we shall also count in the non-degenerate cases.

\begin{theorem}\label{third}
Let $0\leq k\leq n$ and $r\geq 1$. Then $b_{n,k,r}$ is the total number of matchings in the graph $G_{n,k,r}$, while $\ell_{n,k,r}$ is the total number of matchings in the graph $H_{n,k,r}$.
\end{theorem}

\begin{proof}
I. We begin with the proof of the statement for the $r$-Bell triangle. Denote by $b'_{n,k,r}$ the number of matchings in the graph $G_{n,k,r}$.

For $n=k$, an easy consequence of \cite[Proposition 5.1]{NyulRacz2021} gives that the number of matchings in the graph $G_{n,n,r}$ is $B_{n,r}$, because the deleted vertex $w_{n+r}$ was an isolated vertex, hence $b'_{n,n,r}=B_{n,r}$.

For $1\leq k\leq n$, a matching in the graph $G_{n,k,r}$ belongs to one of the following two cases:

If the matching contains the edge $e=\{v_{k+r},w_{k+r-1}\}$, then we have to find a matching in the graph $G_{n,k,r}-v_{k+r}-w_{k+r-1}$, which is isomorphic to the graph $G_{n-1,k-1,r}$ (by decreasing those indices of vertices by $1$ which are greater than the index of the vertex deleted from their partite set).

If the matching does not contain this edge $e$, then we have to find a matching in the graph $G_{n,k,r}-e$, which is isomorphic to the graph $G_{n,k-1,r}$ (simply by renaming $w_{k+r-1}$ to $w_{k+r}$).

Therefore, $b'_{n,k,r}=b'_{n-1,k-1,r}+b'_{n,k-1,r}$.

II. Now we continue with the proof for the $r$-Bell--Lah triangle. Let $\ell'_{n,k,r}$ be the number of matchings in the graph $H_{n,k,r}$.

For $n=k$, it follows from \cite[Theorem 2.1]{NyulRacz2021} that the number of matchings in the graph $H_{n,n,r}$ is $L_{n,r}$, because it is a complete bipartite graph having partite sets of cardinalities $n$ and $n+2r-1$, therefore $\ell'_{n,n,r}=L_{n,r}$.

For $1\leq k\leq n$, we can distinguish again two types of matchings in the graph $H_{n,k,r}$:

If the matching contains the edge $e=\{v_{n+2r-1},w_{k+2r-1}\}$, then we have to find a matching in the graph $H_{n,k,r}-v_{n+2r-1}-w_{k+2r-1}$, which is isomorphic to $H_{n-1,k-1,r}$ (by decreasing those indices of vertices in $B$ by $1$ which are greater than $k+2r-1$).

If the matching does not contain this edge $e$, then we have to find a matching in the graph $H_{n,k,r}-e$, which is isomorphic to the graph $H_{n,k-1,r}$ (by shifting the indices of vertices in $A$ by $1$ modulo $n$).

Therefore, $\ell'_{n,k,r}=\ell'_{n-1,k-1,r}+\ell'_{n,k-1,r}$.
\end{proof}

\begin{remark}
If we reformulate the first half of this theorem in terms of rook placements in case of $r=1$, then it gives back the statement of H.~W.~Becker \cite{Becker}.
\end{remark}

\section{Dobi\'{n}ski-type formulas}

Y.~Sun and X.~Wu \cite{Sun} proved a Dobi\'{n}ski-type formula for the entries of the ordinary Bell triangle. The reason for the name of the formula is that it was G.~Dobi\'{n}ski who expressed a Bell number as the product of the reciprocal of $e$ and an infinite series.

Using our second interpretation, we can derive such formulas for the entries of the $r$-Bell and $r$-Fubini triangles quite easily. Although it does not work for the $r$-Bell--Lah triangle, we have a Dobi\'{n}ski-type formula in this case as well, even though it is a more complicated expression. In this theorem, a power with underlined and overlined exponents denote the falling and rising factorials of the base, respectively.

\begin{theorem}\label{Dobinski}
If $0\leq k\leq n$ and $r\geq 0$, then
\[
b_{n,k,r}=\frac{1}{e}\sum_{j=0}^{\infty}\frac{(j+r)^k(j+r-1)^{n-k}}{j!},
\]
\[
f_{n,k,r}=\sum_{j=0}^{\infty}\frac{j^k(j-1)^{n-k}j^{\underline{r}}}{2^{j+1}},
\]
\[
\ell_{n,k,r}=\frac{1}{e}\sum_{j=0}^{\infty}\frac{1}{j!}\sum_{i=0}^{n-k}(-1)^{i}\binomial{n-k}{i}(j+2r)^{\overline{n-i}}.
\]
\end{theorem}

\begin{proof}
We combine our Theorem~\ref{second} with \cite[Theorem 2.5]{BaloghNyul2014}, since the latter enables us to find a Dobi\'{n}ski-type formula for the Bell number of a graph in terms of its chromatic polynomial. If $G$ is an $n$-vertex forest with $k$ components, then the chromatic polynomials of $G\cup K_r$ and $C_n\cup K_r$ are $x^k(x-1)^{n-k}x^{\underline{r}}$ and $((x-1)^n+(-1)^n(x-1))x^{\underline{r}}$, respectively.

For $1\leq k\leq n$, we have
\begin{eqnarray*}
\lefteqn{b_{n,k,r}=B_{G\cup K_r}=\frac{1}{e}\sum_{j=0}^{\infty}\frac{j^k(j-1)^{n-k}j^{\underline{r}}}{j!}}\\
&=&\frac{1}{e}\sum_{j=r}^{\infty}\frac{j^k(j-1)^{n-k}}{(j-r)!}=\frac{1}{e}\sum_{j=0}^{\infty}\frac{(j+r)^k(j+r-1)^{n-k}}{j!},
\end{eqnarray*}
and
\begin{eqnarray*}
\lefteqn{b_{n,0,r}=B_{C_n\cup K_r}+(-1)^{n+1}r}\\
&=&\frac{1}{e}\sum_{j=0}^{\infty}\frac{((j-1)^n+(-1)^n(j-1))j^{\underline{r}}}{j!}+(-1)^{n+1}r\\
&=&\frac{1}{e}\sum_{j=r}^{\infty}\frac{(j-1)^n+(-1)^n(j-1)}{(j-r)!}+\frac{(-1)^{n+1}}{e}\sum_{j=0}^{\infty}\frac{j+r-1}{j!}\\
&=&\frac{1}{e}\sum_{j=0}^{\infty}\frac{(j+r-1)^n}{j!}.
\end{eqnarray*}

The proof can be carried out similarly for the entries of the $r$-Fubini triangle by using \cite[Theorem 2.3]{BaloghNyul2021}.

We can verify the last statement for the entries of the $r$-Bell--Lah triangle by induction on $n$.
\end{proof}

\end{document}